\documentclass[12pt]{amsart}

\makeatletter
\usepackage[letterpaper,margin=1in]{geometry}
\usepackage{mathtools}
\usepackage{amsmath, amssymb, amsfonts, amstext, amsthm}

\def\makeCal#1{\expandafter\def\csname c#1\endcsname{\mathcal{#1}}}
\def\makeBB#1{\expandafter\def\csname #1#1\endcsname{\mathbb{#1}}}
\def\makeFrak#1{\expandafter\def\csname f#1\endcsname{\mathfrak{#1}}}
\def\makeRM#1{\expandafter\def\csname r#1\endcsname{\mathrm{#1}}}

\count@=0
\loop
\advance\count@ 1
\edef\y{\@Alph\count@}\expandafter\makeCal\y
\expandafter\makeBB\y
\expandafter\makeFrak\y
\expandafter\makeRM\y
\ifnum\count@<26
\repeat

\theoremstyle{plain}
\newtheorem{thm}{Theorem}
\newtheorem{cor}[thm]{Corollary}
\newtheorem{lem}[thm]{Lemma}

\newtheorem{prop}[thm]{Proposition}

\theoremstyle{definition}
\newtheorem{rem}[thm]{Remark}

\DeclareMathOperator{\Sing}{Sing}

\DeclareMathOperator{\Pic}{Pic}
\DeclareMathOperator{\Sym}{Sym}
\DeclareMathOperator{\im}{Im}

\DeclareMathOperator{\Bs}{Bs}

\usepackage{thmtools}
\usepackage{hyperref} 
\usepackage{cleveref}
\crefname{thm}{theorem}{theorems}
\crefname{prop}{proposition}{propositions}
\crefname{lem}{lemma}{lemmas}
\Crefname{lem}{Lemma}{Lemmas}

\author{Samuel Grushevsky}
\address[Samuel Grushevsky]{Department of Mathematics and Simons Center for Geometry and Physics, Stony Brook University, Stony Brook, NY 11794-3651}
\email{samuel.grushevsky@stonybrook.edu}

\author{Anatoli Shatsila}
\address[Anatoli Shatsila]{Doctoral School of Exact and Natural Sciences, Jagiellonian University in Krak\'ow, ul. prof. Stanisława Łojasiewicza 6, 30-348 Kraków, Poland}
\email{anatoli.shatsila@doctoral.uj.edu.pl}

\date{}

\begin{document}

\title{The \texorpdfstring{$\Gamma_{00}$}{Gamma00} conjecture and hyperelliptic Jacobians}

\begin{abstract}
    We present two proofs of the $\Gamma_{00}$ conjecture of van Geemen and van der Geer \cite{vdG} and an application to a question of Smith and Varley on the geometry of the Gauss map.
\end{abstract}

\maketitle 

\section{Introduction}
Let $(A,\Theta)$ be a $g$-dimensional complex principally polarized abelian variety (ppav). We can then write $A = \CC^g/(\ZZ^g + \tau \ZZ^g)$ for a symmetric $g \times g$ matrix $\tau$, whose imaginary part is positive-definite, and define for such $\tau$, in the Siegel upper half-space, and for $z\in\CC^g$, the theta function
\[
\theta(z) = \theta(\tau,z)\coloneqq\sum_{n\in\ZZ^g} e^{\pi in^t(\tau n+2z)}.
\]
The theta function is quasiperiodic with respect to addition to $z$ of vectors in the lattice $\ZZ^g+\tau\ZZ^g$, and its zero locus on $\CC^g$ thus descends to a well-defined divisor on $A$, which defines the principal polarization, and which by abuse of notation we also denote $\Theta\subset A$. We call a ppav indecomposable, and write ippav, if it is not a polarized product of two lower-dimensional ppavs; equivalently, if the theta divisor is irreducible.

A basis of $H^0(A,2\Theta)$ is given by theta functions of the second order
\[
\Theta[\epsilon](z) = \Theta[\epsilon](\tau,z)\coloneqq\sum_{n\in\ZZ^g}
e^{\pi i(2n+\epsilon)^t\left(\tau\left(n+\frac{\epsilon}2\right)+2z\right)}
\]
for all $\epsilon\in(\ZZ/2\ZZ)^g$. The Kummer map
$$K: A/ \pm 1 \hookrightarrow \PP^{2^g-1}$$  given by the linear system $|2\Theta|$ is an embedding for any ippav. Since all theta functions of the second order, and thus all sections of $2\Theta$, are even functions of $z$, a section of $2\Theta$ vanishes at $z=0$
to order at least $4$ if and only if it vanishes together with all its second derivatives. The linear system $\Gamma_{00}\subset H^0(A,2\Theta)$ is defined as
\[
\Gamma_{00}\coloneqq\{s\in H^0(A,2\Theta)\colon 0=s(0)= \partial_{z_i}\partial_{z_j}s(0)=0 \ \forall i,j\},
\]
where $\partial_{z_i}=\frac{\partial}{\partial z_i}$. The $\Gamma_{00}$ conjecture of van Geemen and van der Geer \cite{vdG} is that an ippav $(A,\Theta)$ is a Jacobian $J(C)$ of some smooth curve $C$ if and only if the base locus $V_{00}\coloneqq\Bs(\Gamma_{00})$ has dimension at least two, and it is known by \cite{Welters} that indeed for $A=J(C)$ and for $g\ge 5$, the base locus $V_{00}$ is the surface $C-C\subset J(C)$. A stronger version of this conjecture is that an ippav $(A,\Theta)$ is a Jacobian if and only if $\dim V_{00}>0$, in particular including the case of a potential higher-dimensional component away from the origin. The strongest possible version of the $\Gamma_{00}$ conjecture, that for an ippav of dimension $g\ge 5$ the base locus $V_{00}$ is supported at the origin unless it is a Jacobian, was disproved by the first named author in \cite{CT}.

Our main result in this paper is the proof of the stronger version of the $\Gamma_{00}$ conjecture.
\begin{thm}\label{thm:Gamma00}
    Let $(A,\Theta)$ be an indecomposable principally polarized abelian variety of dimension $g\ge 4$, and let $V_{00} = \Bs(\Gamma_{00})$. Then $\dim V_{00} > 0$ if and only if $(A, \Theta)$ is a Jacobian of a smooth curve.
\end{thm}
Throughout this paper, when we write $V_{00}$, we mean the reduced base locus, forgetting its scheme structure.

We furthermore recall that the $\Gamma_{00}$ conjecture implies the characterization of hyperelliptic Jacobians by the fact that their Seshadri constant is less than two:
\begin{cor}\label{cor:Seshadri}
An ippav of dimension $g \geq 4$ is a Jacobian of a hyperelliptic curve if and only if the Seshadri constant of its principal polarization $\Theta$ is strictly less than 2.
\end{cor}
Indeed, this deduction is due Lazarsfeld, as discussed by Debarre \cite[Rem.~2]{Debarre}. In particular the Seshadri constant, which is defined to be
$$
\epsilon(A,\Theta)\coloneqq\inf_{C\subset A}\tfrac{\Theta \cdot C}{\operatorname{mult}_xC}
$$
where $x\in A$ is any point, and $C\ni x$ is any curve (this is independent of $x$ by translations) is $2g/(g+1)$ for hyperelliptic Jacobians, as first computed by Lazarsfeld (see \cite[Thm.~7]{Debarre}), while \cite[Rem.~2]{Debarre} shows that $\Gamma_{00}$ implies this statement for ippavs. We also refer to the recent preprint of Alvarado \cite{Alvarado} discussing further ideas in this direction.

\medskip
While in \Cref{sec:Gamma00} we give a complete proof of \Cref{thm:Gamma00} by reducing to Schreieder's \cite{Schreieder} criterion characterizing Jacobians by the existence of a curve summand of the theta divisor, in \Cref{sec:Gamma00surface} we give an alternative independent proof of the original statement of the conjecture: that an ippav with $\dim V_{00}\ge 2$ is a Jacobian. That proof proceeds by using an ingenious cubic incidence statement \Cref{prop:cubic}, of independent interest, to reduce to the special case of the $\Gamma_{00}$ conjecture for the case of the matrix of Kummer linear dependencies having rank at most two, which was resolved by the first author in \cite{Grushevsky}. The proof of the rank two case of the $\Gamma_{00}$ was by reducing to the semidegenerate case of the trisecant conjecture, which was originally proven by Krichever \cite{Krichever}. More recently an algebro-geometric proof of this semidegenerate case of the trisecant conjecture was completed by Meng and Popa \cite{MP} and Huang and Jiang \cite{HJ} who, based on heavily AI results of Chen \cite{Chen} proved Debarre's reducedness conjecture for the base loci of linear series, thus closing the gap in the proof by Arbarello, Codogni, and Pareschi \cite{ACP}. We will return elsewhere to the circle of ideas around the trisecant conjecture.


As an application of the techniques developed in \Cref{sec:Gamma00}, in \Cref{sec:gauss_div} we give an affirmative answer to a question of Smith and Varley \cite{SmithVarley}, showing that Jacobians are characterized among ippav by the existence of a nondegenerate curve of generically reducible Gauss divisors.

\subsection*{AI usage}
The ideas of these proofs were discovered by the two of us independently in conversations with AI. In particular, the first author has been exploring the circle of ideas around the various versions of the trisecant conjecture, from an algebro-geometric viewpoint, but using methods of integrable systems. The integrable systems approach to the $\Gamma_{00}$ conjecture still has not worked out, but on November 16, 2026 ChatGPT 6 Astra eventually came up  with the idea of the first proof presented in \Cref{sec:Gamma00}. The second author had been unsuccessfully trying to construct a counterexample to the conjecture until November 17, 2026, when ChatGPT 6 Astra produced the second proof presented in \Cref{sec:Gamma00surface}, followed by the first proof a day later. Following a private exchange of ideas, we collaborated on writing this paper. We have written the entirety of the text of the paper ourselves. 

\subsection*{AI context}
On December 3, 2026, Ryo Nishimura posted on hexagon AI output proving the weaker version of the $\Gamma_{00}$ conjecture, that is the statement that $\dim V_{00}\ge 2$ implies an ippav is a Jacobian, by a method that combines various aspects of our two proofs, using some of the same notation. We can only surmise that ChatGPT trained on our conversations with it, and then regurgitated them. Ryo Nishimura contacted us, and graciously agreed to withdraw his postings, to allow the development of human and human-understood mathematics.

\subsection*{Acknowledgements} 
The authors would like to thank Nelson Alvarado for stimulating discussions and questions. The second author has been supported by the Polish National Science Centre project no. 2024/53/N/ST1/01634. The first author has benefitted from ChatGPT for academic researchers provided by OpenAI.

\section{Preliminaries}\label{sec: prelims}
In this section, we recall some results on the Gauss map, and a restatement of the $\Gamma_{00}$ conjecture via the Kummer map, following \cite{Grushevsky, vdG}. 

\subsection{The \texorpdfstring{$\Gamma_{00}$}{Gamma00} conjecture and the Kummer variety}
Writing any section $s\in H^0(A,2\Theta)$ as a linear combination 
$s=\sum s_\epsilon\Theta[\epsilon]$, the conditions for $s$ to be in 
$\Gamma_{00}$ become linear conditions on the coefficients $s_\epsilon$. Thus
\[
V_{00}=\left\{z\in A:\ K(z)\in\left\langle K(0),\partial_{z_i}\partial_{z_j}K(0)
\right\rangle_{\text{linear span}}\right\}.
\]
The statement of the $\Gamma_{00}$ conjecture in terms of the Kummer embedding is then the following.

\noindent
\textbf{$\Gamma_{00}$ Conjecture in terms of the Kummer maps}.
\emph{If for an ippav $(A,\Theta)$ there exists a curve $T \subset A$ such that for any $p\in T$ there exist complex numbers $c_p,c_{ij,p}\in\CC$, for $1\leq i,j\leq g$ (all depending on $p$) such that}
\begin{equation}
    \label{eq: reformulation}
    K(p)=c_pK(0)+\sum_{i,j=1}^{g}c_{ij,p}\partial_{z_i}\partial_{z_j}K(0),
\end{equation}
\emph{then $(A,\Theta)$ is a Jacobian.}

We note that since the order of differentiation does not matter we can take the matrix $C_p \coloneqq [c_{ij,p}]_{1\leq i,j\leq g}$ to be symmetric. The first author proved the $\Gamma_{00}$ conjecture under an assumption that the rank of $C_p$ is at most $2$, by reducing it to the semidegenerate case of the trisecant conjecture, proven by Krichever \cite{Krichever}:

\begin{thm}[{\cite[Thm.~1]{Grushevsky}}]
\label{thm:special_case}
An ippav $(A,\Theta)$ is a Jacobian if and only if there exist a point  $p\in A\setminus\{0\}$, vectors $U,V\in\CC^g$, and a constant $c_p\in\CC$ such that
\begin{equation}
K(p)=c_pK(0)+\partial_U\partial_V K(0).
\end{equation}
\end{thm}

In \Cref{sec:Gamma00surface} we show that $\dim V_{00} \geq 2$ already implies that there exists $p\in V_{00} \setminus \{0\}$ such that the rank of $C_p$ is at most two, which hence proves the $\Gamma_{00}$ conjecture for the case $\dim V_{00}\ge 2$ by reduction to this statement. 

\subsection{The Gauss map and quadrics associated with $V_{00}$}
We now recall the setup for our main tool, the Gauss map $\gamma:\Theta\dashrightarrow \PP^{g-1}$ of a theta divisor of a ppav, given on the smooth locus by
\[
\gamma\colon \Theta_{sm} \ni z\mapsto[\nabla\theta(z)] \in\PP(T_0^*A)\,,
\]
where $\nabla$ denotes the gradient in the $z$-direction, that is $\nabla\theta(z)=[\partial_{z_1}\theta(z),\dots, \partial_{z_g}\theta(z)]$.
The map $\gamma$ is dominant and generically finite if $A$ is indecomposable. Since the Gauss map is not defined on the singular locus of $\Theta$, we will often work with the resolution. Let $\pi\colon X\to\Theta$ be a smooth projective resolution of singularities resolving the Gauss map, and let
\[
\widetilde\gamma\colon X\to\PP(T_0^*A)
\]
be the induced morphism. We write $a$ for the composition $a\colon X\xrightarrow{\pi}\Theta\hookrightarrow A$. There exists a dense open subset $U\subseteq X$ on which $\pi$ is an isomorphism onto an open subset of $\Theta_{\mathrm{sm}}$ and $\widetilde\gamma$ is \'etale. Moreover, denoting henceforth by $\Theta_x \coloneqq t_x^*\Theta = \Theta-x$ the translation of the theta divisor by a point $x\in A$, we recall

\begin{lem}[{\cite[Lem.~7 and Lem.~8]{Schreieder}}]
    The pullback $a^*$ induces an isomorphism
    \begin{equation}
        \label{eq: Pic^0}
        a^*\colon \Pic^0(A)\xrightarrow[]{\sim}\Pic^0(X).
    \end{equation}
    Moreover, for any $0\neq x\in A$, we have
\begin{equation}\label{eq:H0equal}
H^0(A,\Theta_x)\simeq H^0(X,a^*\Theta_x)\,.
\end{equation}
\end{lem}

Note that any point $x \in V_{00}\setminus\{0\}$ defines a quadric in $\PP(T_0^*A)$, given by $Q_x(\xi) = \xi^{\top}C_x\xi$, where $C_x$ is the matrix of the values of $c_{ij,x}$ defined above.  

\begin{lem}\label{lem:containment}
Denoting $E_x\coloneqq\Theta\cap\Theta_x$, for every $x\in V_{00}\setminus\{0\}$, we have
\[
\gamma(E_x\cap\Theta_{\mathrm{sm}})\subseteq V(Q_x),
\]
where $V(Q_x)\subset \PP(T_0^*A)$ denotes the zero locus of the quadric.
\end{lem}
\begin{proof}
By  Riemann's bilinear addition theorem, for any \(w,z\in\CC^g\), we have
\begin{equation}
\label{eq: main-identify-for-K}
\theta(z+w)\theta(z-w)=\sum_{\epsilon\in(\ZZ/2\ZZ)^g}\Theta[\epsilon](z)\Theta[\epsilon](w)=K(w)^\top K(z)
\end{equation}
where we think of the Kummer images $K(y),K(z)$ as vectors in $\CC^{2^g}$.

Then the equation
\[
K(w)^\top K(x)=c_xK(w)^\top K(0)+\sum_{i,j=1}^g c_{ij,x}K(w)^\top\partial_{z_i}\partial_{z_j}K(0).
\]
becomes 
\begin{equation}
\label{eq: almost_done}
\theta(w+x)\theta(w-x)= c_x\theta(w)^2+\sum_{i,j=1}^g c_{ij,x}
K(w)^\top\partial_{z_i}\partial_{z_j}K(0).
\end{equation}
Differentiating both sides of \eqref{eq: main-identify-for-K} twice and evaluating at $z = 0$, we get
\[
K(w)^\top\partial_{z_i}\partial_{z_j}K(0)=2\Big(\theta(w)\partial_i\partial_j\theta(w)-\partial_i\theta(w)\partial_j\theta(w)\Big).
\]
Substituting this expression into \eqref{eq: almost_done} and restricting to $\Theta = \{\theta = 0\}$, we obtain 
\begin{equation}\label{eq:two-thetas}
    \theta(w-x)\theta(w+x) = -2Q_x(\nabla\theta(w)).
\end{equation}
Since for all $w \in E_x$ we have $\theta(w) = \theta(w+x) = 0$, we get $\gamma(E_x \cap \Theta_{sm}) \subseteq V(Q_x)$.
\end{proof}

We note that $Q_x$ is non-zero for $x \neq 0$, by \eqref{eq:two-thetas} and the fact that the theta divisor is not preserved by any translation. 

\section{A proof of the \texorpdfstring{$\Gamma_{00}$}{Gamma00} conjecture} \label{sec:Gamma00}

In this section, we give a proof of \Cref{thm:Gamma00} by reducing to Schreieder's following characterization of Jacobians:

\begin{thm}[{\cite[Thm.~1]{Schreieder}}]\label{thm:schreieder}
    Let $(A,\Theta)$ be an ippav of dimension $g$. Suppose that there is a curve $C \subset A$ and a codimension two subvariety $Y \subset A$ such that 
    \[
    \Theta = C + Y.
    \]
    Then $C$ is smooth and there is an isomorphism $(A, \Theta) \simeq (J(C), \Theta_C)$, which identifies $C$ and $Y$ with translates of $W_1(C)$ and $W_{g-2}(C)$, respectively.  
\end{thm}

Since the statement that for Jacobians $\dim V_{00} = 2$ is by now classical \cite{Fay, Welters}, to prove \Cref{thm:Gamma00} it is enough to use the assumption that $\dim V_{00}>0$ on some ippav to construct a decomposition $\Theta = C+Y$. If $\dim V_{00}>0$, then of course there exists a quasi-projective curve $T$ contained in the smooth locus of $V_{00}$. It is then very tempting to just try to use the closure of such $T$ as the $C$ for Schreieder's characterization of Jacobians, but a simple example shows that this cannot work in general. Indeed, suppose $A$ is the Jacobian of a curve $C$ of genus $g\ge 5$, whence we know that $V_{00}=C-C$. If we fix a point $p\in C$, and then consider the curve $C-p\subset V_{00}$, then taking its theta dual will precisely reconstruct $Y=W_{g-2}(C)$ in this case. However, suppose that $C$ is hyperelliptic, with $\sigma$ being its hyperelliptic involution, in which case its Abel-Jacobi image $C$ is identified with the Abel-Jacobi image of $-C$ as a set, with the map induced by $\sigma$. Then we could also start with a curve $T=\{p-\sigma(p)\colon p\in C\}$, and then one can check that its theta-dual is only $(g-3)$-dimensional, and indeed by the theorem above, the theta divisor on this hyperelliptic Jacobian would not admit a decomposition of the form $T+Y=\Theta$. Thus the proof below starts from $T$ and constructs a different curve $C$ by looking at appropriate translates of the theta divisor.

\begin{proof}[Proof of \Cref{thm:Gamma00}]
Assume that $\dim V_{00} > 0$, and let $T$ be an irreducible open curve contained in the smooth locus of $V_{00}\setminus \{0\}$. We work with the desingularization $\pi\colon X\to\Theta$ from \Cref{sec: prelims} inducing the map $a:X\to A$, and we follow the notation defined there. 

For any $t\in T$, we denote $D_t\coloneqq \pi^*(\Theta_t|_\Theta)$. By definition, $\cO_X(D_t)\simeq a^*\Theta_t$, and as a set $D_t=a^{-1}(E_t)$, where $E_t=\Theta\cap\Theta_t$ was defined in the previous section. For any $t$, write 
$$D_t = m_1Z_{1,t} + \ldots + m_kZ_{k,t}$$ 
as a sum of prime divisors on $X$. After possibly shrinking $T$ and a finite base change, we may assume that $Z_{i,t}$ vary algebraically in $t$, and that $m_i$ are independent of $t$. Since $\cO_X(D_t)$ varies with $t$ and the multiplicities $m_i$ are constant, there must exist an index $i$ such that 
\[
t \mapsto \cO_X(Z_{i,t}) \in \Pic(X)
\]
is a nonconstant map of $T$. We fix such an index $i$ and write $Z_t\coloneqq Z_{i,t}$. Since the divisors $Z_t$ vary in a family, for any fixed $t_0\in T$ we must have
\[
\cO_X(Z_t-Z_{t_0})\in\Pic^0(X)\,,
\]
and using the identification \eqref{eq: Pic^0} then gives a nonconstant map $b\colon T\to A$ such that
\[
\cO_X(Z_t-Z_{t_0})\simeq a^*(\Theta_{b(t)}-\Theta).
\]
Therefore, for any $t,s\in T$, we have
\begin{equation}\label{eq: difference_of_Z}
    \cO_X(Z_t-Z_s)\simeq a^*(\Theta_{b(t) - b(s)} - \Theta).
\end{equation}
We will prove that the closure $C$ of the image of $-b(T)$ in $A$ (where the minus sign is just for convenience) does indeed admit a theta dual $Y$, so that Schreieder's criterion applies. 

We first claim that the Zariski closure of the union $\bigcup_{t\in T} Z_t$ is all of $X$. Indeed, if $\overline{\bigcup_{t\in T} Z_t} = F \subsetneq X$ were a proper closed subset, then $F$ would have finitely many irreducible components of codimension one in $X$. But then since $T$ is irreducible, the map $t\mapsto\cO_X(Z_t)$ would be constant, which is a contradiction. 

Therefore, for general $t\in T$, the divisor $Z_t$ meets the open subset $U\subseteq X$ on which the Gauss map $\widetilde\gamma$ is \'etale, and thus for such $t$
\[
H_t\coloneqq\widetilde\gamma(Z_t)\subseteq\PP(T_0^*A)
\]
is an irreducible hypersurface, which by \Cref{lem:containment} is contained in \(V(Q_{t})\). Since $Q_{t}$ is a nonzero quadric, $H_t$ must either be a hyperplane or an irreducible quadric.

We will now complete the proof of the theorem using the following key
\begin{lem}\label{lem:hyperplane}
    For $t\in T$ general, $H_t$ is a hyperplane.
\end{lem}

By the lemma, for $t$ general $\widetilde{\gamma}(Z_t)=H_t=\langle u_t\rangle^\bot$ for some $u_t\in T_0A\setminus\{0\}$. Then the zero locus $G_t$ of $a^*\partial_{u_t}\theta$ on $X$ contains $Z_t$, and we can write $G_t=Z_t+M_t$ for an effective divisor $M_t$. For general $t,s\in T$, we have
$$\cO_X(Z_t+M_s) \simeq \cO_X(Z_t-Z_s)\otimes\cO_X(Z_s+M_s) \simeq a^*\Theta_{b(t)-b(s)}.$$
Then for $b(t)\ne b(s)$ (which is the case for general points, since the image of $b$ is a curve), by \eqref{eq:H0equal} 
$$h^0(X, a^*(\Theta_{b(t)-b(s)})) = h^0(A,\Theta_{b(t)-b(s)}) = 1.$$ 
Thus, $Z_t+M_s$ is the zero divisor on $X$ of the pullback of the theta function translated by $b(t)-b(s)$ defining $\Theta_{b(t)-b(s)}$. In particular,
$$a(Z_t)+b(t)-b(s)\subseteq\Theta.$$

For a general $t\in T$, let $Z\coloneqq a(Z_t)+b(t)$. By varying $s\in T$ and taking the closure $C=\overline{-b(T)}$, we obtain $$Z+C\subseteq\Theta.$$ 
If the inclusion is strict for general $t\in T$, then 
$$\dim\left(a(Z_t)+b(t)+C\right)=g-2.$$ 
This would then imply 
$$a(Z_t)+b(t)+c=a(Z_t)+b(t)+C$$ 
for every $c\in C$, and thus in particular
$$a(Z_t)+(c_1-c_2)=a(Z_t)$$
would hold for any $c_1,c_2\in C$ and for general $t\in T$. Since the divisors $Z_t$ sweep out $X$, we obtain $\Theta+(c_1-c_2)=\Theta$ with $c_1-c_2 \neq 0$, contradicting the fact that $\Theta$ is not invariant under any nontrivial translation. Therefore, for general $t\in T$, we must have $\Theta=Z+C$. By Schreieder's theorem \cite[Theorem 1]{Schreieder}, $(A,\Theta)$ is the polarized Jacobian of a smooth projective curve.
\end{proof}
\begin{rem}
For the example of the curve $T=\{p-\sigma(p)\}=\{2p\}$ in a hyperelliptic Jacobian discussed before the proof, one can trace through the proof and use Riemann's theta singularity theorem to see that the curve $C$ constructed in the proof is indeed the Abel-Jacobi image of the hyperelliptic curve, translated by a Weierstrass point.
\end{rem}

It remains to prove the lemma.
\begin{proof}[Proof of \Cref{lem:hyperplane}]
We need to prove that $H_t$ cannot be an irreducible quadric, for $t \in T$ general. For contradiction assume that \(\deg H_t = 2\) for a general $t$. For a general $t$ and general $\xi \in H_t$, write 
$$\{y_1,\ldots, y_m\} \coloneqq \widetilde{\gamma}^{-1}(\xi) \cap Z_t.$$ Define a rational map $s_t: H_t \dashrightarrow A$ by 
$$s_t(\xi) \coloneqq \sum_{i=1}^m a(y_i).$$ 
We will now show that this map $s$ in fact depends neither on $t$ nor on $\xi$. Indeed, since $H_t$ is a rational variety, its image in the abelian variety $A$ has to be a point, which we simply denote by $s(t)\in A$, and we now investigate how that depends on $t\in T$. If $s: T \dashrightarrow A$ is nonconstant, denote $S\subset A$ the closure of its image. Let $\cJ$ be the incidence variety parameterizing tuples $(t, \xi, y_1,\ldots, y_m)$ as above. Since the dominant map $\cJ \to S$ is smooth at a general point $t \in T$ and a general $\xi \in H_t$, it follows that
\[
T_{s(t)}S \subset T_{a(y_1)}\Theta + \ldots + T_{a(y_m)}\Theta = \ker \xi. 
\]
Varying $\xi$ and taking the closure we see that $H_t \subseteq \PP((T_{s(t)}S)^\bot)$, which is impossible as $H_t$ is a quadric. Therefore, $s$ is a constant independent of $t$, and we denote it $s_0$.

\smallskip
Now let $\ell \subset \PP(T_0^*A)$ be a general line and $Y\coloneqq \widetilde \gamma^{-1}(\ell) \subset X$ be its preimage. Using Bertini and the fact that $\widetilde{\gamma}$ is generically finite, we can assume that $Y$ is a smooth irreducible curve. For a general $t \in T$, denote then $\{\xi_1,\xi_2\} \coloneqq \ell \cap H_t$. Then denoting $N_t \coloneqq Y \cap Z_t$ we have
$$N_t = \left(Z_t \cap \widetilde{\gamma}^{-1}(\xi_1)\right) \sqcup \left(Z_t \cap \widetilde{\gamma}^{-1}(\xi_2)\right) \Longrightarrow \sum_{y \in N_t} a(y) = 2s_0.$$ 
Let $F \colon J(Y) \to A$ be a map induced by $a_Y = a|_{Y} \colon Y \to A$, and fix a general $t_0 \in T$. Then by the above and by \eqref{eq: difference_of_Z} restricted to $Y$, we obtain 
$$F(a_Y^*(\Theta_{b(t)-b(t_0)}-\Theta)) =F(\cO_Y(N_t-N_{t_0}))=0.$$ 
Define the map $\varphi\colon A\to A$ by
$$\varphi(d)\coloneqq F(a_Y^*(\Theta_d-\Theta)).$$ 
We claim that $\varphi$ is an isogeny. First, let us show that $F$ is surjective, or, in other words, that $a_Y(Y)$ generates $A$. If not, $a_Y(Y)$ is contained in a translate of a proper abelian subvariety $B \subsetneq A$; denote $p\colon A \to A/B$ the quotient map. Take any ample line bundle $M$ on $A/B$. Since $p \circ a_Y$ is a constant map, $\deg_Y(a^*p^*M) = 0$. Take two general points $x_1, x_2 \in X$ such that a line $\ell_0$ spanned by $\widetilde{\gamma}(x_1)$ and $\widetilde{\gamma}(x_2)$ is general. Since $\widetilde{\gamma}^{-1}(\ell_0)$ is numerically equivalent to $Y$, $\deg_{\widetilde{\gamma}^{-1}(\ell_0)}(a^*p^*M) = 0$, hence the ampleness of $M$ implies that $(p\circ a)(x_1) = (p\circ a)(x_2)$. Thus, $p \circ a$ is constant on $X$, so $\Theta = a(X)$ is contained in a translate of $B$, which is a contradiction. Therefore, $F$ is surjective.

Fixing an Abel-Jacobi map $j\colon Y\to J(Y)$, we have
$$\varphi(d)=F(a_Y^*(\Theta_d-\Theta))=(F\circ j^*\circ\widehat F\circ\lambda_A)(d)=-(F\circ\lambda_{J(Y)}^{-1}
\circ\widehat F\circ\lambda_A)(d),$$
where $\lambda_A\colon A\to\widehat A$ denotes the map given by the polarization. Since $F$ is surjective, $(\ker F)^0$ and $\im (\lambda_{J(Y)}^{-1}\circ \widehat{F}\circ \lambda_A)$ are complementary abelian subvarieties of $J(Y)$, hence $\ker F\cap \im(\lambda_{J(Y)}^{-1}\circ\widehat F\circ\lambda_A)$ is finite, which implies that $\varphi$ is an isogeny. Since $\varphi(b(t) - b(t_0)) = 0$ and $T$ is irreducible, $b(t)$ must be constant. This is finally a contradiction, and so $H_t$ must be a hyperplane for a general $t \in T$.     
\end{proof}

\section{Cubic incidence and the proof of the \texorpdfstring{$\Gamma_{00}$}{Gamma00} conjecture if $\dim V_{00}\ge 2$}\label{sec:Gamma00surface}

In this section we give a different proof of the $\Gamma_{00}$-conjecture under an assumption $\dim V_{00} \geq 2$. The key step is the following proposition of independent interest. We are unaware of such a cubic incidence statement in the literature, and it seems to us very appealing. This proposition will allow us to reduce to the case when matrix $C_x$ has rank two, which was treated in \cite{Grushevsky}.

\begin{prop}\label{prop:cubic}
Let $(A, \Theta)$ be an ippav of dimension $g \geq 3$. Then for every irreducible surface $S\subset A$, the incidence locus
$$
I_S\coloneqq\{(z,x)\in\Theta\times S: z+x\in\Theta,\ z-x\in\Theta\}
$$
contains a subvariety $W$ of dimension $g-1$ dominating both $\Theta$ and $S$.
\end{prop}

\begin{proof}
The proof of this proposition proceeds by a class computation. Indeed, $I_S$ is defined by three equations, which is thus a zero locus of a section of a rank three bundle. We then represent the top Chern class as a cycle supported on this incidence locus, and by suitably pulling back differential forms from various factors we will deduce that the projections from $I_S$ are dominant.

Take a smooth projective resolution $f: X \to S$ and let $Y \coloneqq  A \times X$. We define three maps $Y \to A$ by
$$p(z,t) \coloneqq z, \qquad F_+(z,t) \coloneqq z+f(t), \qquad F_-(z,t) \coloneqq z-f(t)\,,$$
and put 
$$s \coloneqq  (p^*\theta, F_+^*\theta, F_-^*\theta) \in H^0(Y, E)\,,$$  where the rank three vector bundle is defined as
$$E \coloneqq  p^*\cO_A(\Theta) \oplus F_+^*\cO_A(\Theta) \oplus F_-^*\cO_A(\Theta)\,.$$ 
The zero locus $Z$ of the section $s$ consists of $(z,t) \in Y$ such that $z, z \pm f(t) \in \Theta$, which is precisely the cubic incidence that we want. Since $s$ does not vanish on $U \coloneqq Y \setminus Z$, it defines a trivial line subbundle of $E|_U$, and thus $c_3(E|_U)=0$. Therefore the localization exact sequence for Chow groups 
$$A_{g-1}(Z) \to A_{g-1}(Y) \to A_{g-1}(U) \to 0$$ 
implies that 
$$ c_3(E)\cap[Y]=\sum_j n_j[W_j] \in A_{g-1}(Y),$$ 
where $W_j\subseteq Z$ are some integral subvarieties of dimension $g-1$ and $n_j\in\ZZ$. 

We claim that there exists an index $j$ such that $p(W_j)=\Theta$ and $h(W_j)=S$, where $h$ is the composition of the projection $Y\to X$ and the map $f:X\to S$. Choose a basis $e_1,\dots,e_g$ of $H^{1,0}(A)$ such that 
$$\omega=\frac{\sqrt{-1}}{2} \sum_{i=1}^g e_i\wedge\overline{e_i}$$
represents the first Chern class of the polarization, and $\alpha\coloneqq e_1\wedge e_2$ satisfies $f^*\alpha \neq 0$. Define the closed $(g-1,g-1)$-form on $Y$ given by 
$$\eta\coloneqq h^*\alpha\wedge p^*(\overline{\alpha}\wedge\omega^{g-3}).$$
We claim that 
$$0\ne \int_{Y} c_3(E) \wedge \eta = \sum_{j}n_j \int_{W_j} \eta.$$
Once this is proven, this would mean that some $\int_{W_j}\eta\ne 0$. Since $\eta$ includes the $h^*\alpha$ factor, which is a pullback of a form in $H^{2,0}(A)$, this integral being non-zero implies $\dim h(W_j)=2$. But then since $\overline{\alpha}\wedge\omega^{g-3}$ is a form in $H^{g-3,g-1}(A)$, for its $p$-pullback not to vanish we must have   $\dim p(W_j)=g-1$. Since by definition $p(W_j)\subset\Theta$ and $\Theta$ is irreducible, we must have $p(W_j)=\Theta$, and similarly we must have $h(W_j)=S$, proving the cubic incidence.

\smallskip
Thus it remains to prove the claim that
\begin{equation}\label{eq:C3nonzero}
  0\ne \int_{Y} c_3(E) \wedge \eta.
\end{equation}
Note that the form representing $c_3(E)$ is given by $p^*\omega \wedge F_+^*\omega \wedge F_-^*\omega$. Denoting $a_i \coloneqq  p^*e_i$, $b_i \coloneqq  h^*e_i$, we have 
$$F_{\pm}^*\omega =  \frac{\sqrt{-1}}2\sum_{i=1}^g
(a_i\pm b_i)\wedge(\overline{a_i}\pm\overline{b_i})\,$$
Since $\eta$ already includes the $h^*\alpha$ factor that is a $(2,0)$-form on the $X$ factor, it follows that the only summands of $F_\pm^*\omega$ that after multiplication by $\eta$ can have a non-zero contribution to the integral over $Y$ are $\pm \tfrac{\sqrt{-1}}2 a_i\wedge \overline{b_i}$.

Then we compute the part of $c_3(E)$ that has bidegree $(0,2)$ on the $X$ factor to be simply
$$
 c_3(E)^{\deg X=(0,2)}=-\frac12 p^*\omega\wedge\sum_{i<j}a_i\wedge a_j\wedge \overline{b_i}\wedge\overline{b_j}\,.
$$
When taking the wedge product of this with $\eta$, only the summand with $i=1$ and $j=2$ survives, and we thus compute 
$$\int_{Y} c_3(E) \wedge \eta =-\frac{1}{2} \left(\int_A\alpha\wedge\overline{\alpha} \wedge\omega^{g-2}\right) \left(\int_X f^*\alpha\wedge \overline{f^*\alpha}\right)$$
which is finally non-zero, proving the claim \eqref{eq:C3nonzero}, since both $\alpha$ and its pullback $f^*\alpha$ are non-zero holomorphic forms, and $\omega$ is the K\"ahler form.

We showed that there exists an index $j$ such that $p(W_j)=\Theta$ and $h(W_j)=S$. Then $W\coloneqq (p,h)(W_j)\subseteq I_S$ is a $(g-1)$-dimensional subvariety of $\Theta\times S$ dominating both $\Theta$ and $S$, which finishes the proof.
\end{proof}

The original version of the $\Gamma_{00}$ conjecture follows immediately.
\begin{thm}\label{thm: Gamma_00_original}
    Let $(A,\Theta)$ be an indecomposable principally polarized abelian variety of dimension $g \geq 4$ and let $V_{00} = \Bs(\Gamma_{00})$. Then $\dim V_{00} \geq 2$ if and only if $(A, \Theta)$ is a Jacobian of a smooth curve.
\end{thm}

\begin{proof}
We only need to show that if $V_{00}$ contains an irreducible surface $S$, then $(A,\Theta)$ is a Jacobian. Recall the coefficients $c_{ij,x}$ of the linear relation for the Kummer image and its derivatives, and recall that for any $x \in S$, we consider the quadric $Q_x(\xi) = \xi^{\top} C_x \xi$ on $\PP(T_0^*A)$, where $C_x$ is a symmetric $g\times g$ matrix. If $C_x$ has rank at most two for some $x\in S$, then the main result of \cite{Grushevsky} shows that $(A,\Theta)$ is a Jacobian (by reducing to the semidegenerate case of the trisecant conjecture). We will show that in fact $C_x$ has rank at most two for a general $x\in S$.

Let $U \subset \Theta_{\text{sm}}$ be a dense open on which the Gauss map $\gamma$ is \'etale, and let $W \subseteq I_S$ be the subvariety given by \Cref{prop:cubic}. Since $W$ dominates both $\Theta$ and $S$, $W \cap (U \times S)$ is dense in $W$ and still dominates $S$, so for a general $x \in S\setminus \{0\}$, the fiber $B_x \coloneqq  \{z \in U \ | \ (z,x) \in W\}$ of the projection from $W\cap (U\times S)$ to $S$ is non-empty of dimension $g-3$. By \eqref{eq:two-thetas}, since both $\theta(z+x)$ and $\theta(z-x)$ vanish for any $z \in B_x$ and $\gamma$ is \'etale at $z$, the quadric $Q_x$ vanishes to order at least two at $\gamma(z)$, hence $$\gamma(B_x) \subseteq \Sing V(Q_x)=\PP(\ker C_x).$$
But if a quadric on $\PP^{g-1}$ has a kernel of projective dimension at least $g-3$, then its rank is at most 2.
\end{proof}

\section{A characterization of Jacobians via reducible Gauss divisors}\label{sec:gauss_div}

In this section we use the techniques developed in \Cref{sec:Gamma00} to give an affirmative answer to the question of Smith and Varley \cite{SmithVarley} characterizing Jacobians by the existence of a curve of reducible Gauss divisors.

\begin{prop}\label{prop: Smith-Varley-application}
    An ippav of dimension $g \geq 4$ is a Jacobian of a smooth curve if and only if there exists a nondegenerate irreducible curve $T \subset \PP(T_0A)$ such that for a general $t \in T$ the corresponding Gauss divisor is reducible. 
\end{prop}
Here for any $u \in T_0A \setminus \{0\}$, Smith and Varley's \emph{Gauss divisor} $G_u$ is precisely the zero locus on $\Theta$ of the directional derivative $\partial_u\theta$. The pullbacks of these divisors by a resolution map of $\Theta$ were considered in \Cref{sec:Gamma00}.

For a Jacobian of a smooth curve, the image in $\PP(T_0 JC)$ of the canonical map yields a curve with reducible Gauss divisors, which is what led Smith and Varley to ask whether this was a characteristic property of Jacobians. We thus now prove this implication.
\begin{proof}
Take a smooth projective resolution $\pi: X \to \Theta$ from Section \ref{sec: prelims} inducing the map $a: X \to A$. As in the proof of \Cref{thm:Gamma00}, after a finite base change and shrinking $T$, we may choose a family of nonexceptional (for the map $\pi$) prime divisors $Z_t$ on $X$ such that 
    $$\pi^*G_t = Z_t + M_t,$$
where $M_t$ is an effective divisor. Unlike in the proof of \Cref{thm:Gamma00}, we do not yet know that the family of line bundles $\cO_X(Z_t)$ is non-constant, which is what we will prove first. For a contradiction, suppose that $\cO_X(Z_t) = Z$\ for all $t \in T$. Then, since $a^*\Theta = Z \otimes \cO_X(M_t)$, it follows that $\cO_X(M_t) = M$ is also constant for all $t \in T$, so that $a^*\Theta = Z \otimes M$. If $h^0(Z), h^0(M) \geq 2$, then the non-zero quadric 
$$l\coloneqq l_{11}l_{22} - l_{12}l_{21}, \qquad l_{ij} = s_ir_j, \qquad  s_1, s_2 \in H^0(Z), r_1,r_2 \in H^0(M) \text{ linearly independent}$$ 
lies in the kernel of the multiplication map 
$$\Sym^2H^0(X, a^*\Theta) \to H^0(X, a^*(2\Theta)),$$ 
contradicting the dominance of the Gauss map $\widetilde{\gamma}: X \to \mathbb{P}(T_0^*A)$. Therefore either $h^0(Z) = 1$ or $h^0(M) = 1$. This implies that there exists a prime divisor $W \subset \Theta$ contained in $G_t$ for all $t \in T$. However, since $T$ spans the space $\mathbb{P}(T_0A)$, we have $\partial_u\theta|_W = 0$ for all $u \in T_0A$, so $W \subseteq \Sing(\Theta)$, which is impossible, since by assumption $A$ was indecomposable, and thus $\dim\Sing\Theta<g-2$ by the results of Ein and Lazarsfeld \cite{EL}.

Since the family $\cO_X(Z_t)$ is nonconstant, we can continue exactly as in the proof of \Cref{thm:Gamma00} to obtain a decomposition $\Theta=Y+C$, where $C\subset A$ is a curve and $Y\subset A$ is a subvariety of dimension $g-2$ and apply Schreieder's characterization of Jacobians, \Cref{thm:schreieder}.
    
\end{proof}


\end{document}